\documentclass[11pt,a4paper,reqno]{amsart}
\usepackage[T1]{fontenc}
\usepackage{lmodern,amssymb,mathtools}
\usepackage[expansion=false]{microtype}
\usepackage[a4paper,top=22mm,bottom=23mm,left=26mm,right=26mm]{geometry}
\usepackage[unicode,colorlinks=true,linkcolor=black,citecolor=black,urlcolor=blue,
  pdftitle={Complemented Hilbert subspaces and dimension in endpoint Sobolev spaces}]{hyperref}

\newtheorem{theorem}{Theorem}[section]
\newtheorem{proposition}[theorem]{Proposition}
\newtheorem{lemma}[theorem]{Lemma}

\theoremstyle{remark}
\newtheorem{remark}[theorem]{Remark}
\numberwithin{equation}{section}

\newcommand{\T}{\mathbb T}
\newcommand{\R}{\mathbb R}
\newcommand{\Z}{\mathbb Z}
\newcommand{\N}{\mathbb N}
\newcommand{\E}{\mathbb E}
\newcommand{\dd}{\,\mathrm d}
\newcommand{\Id}{\mathrm{Id}}
\newcommand{\tr}{\operatorname{tr}}
\newcommand{\Div}{\operatorname{Div}}
\newcommand{\dv}{\operatorname{div}}
\newcommand{\Per}{\operatorname{Per}}
\newcommand{\supp}{\operatorname{supp}}
\newcommand{\Sym}{\operatorname{Sym}}
\newcommand{\cemb}{\mathrel{\mathop{\hookrightarrow}\limits^{\mathrm c}}}

\allowdisplaybreaks[1]
\title[Complemented subspaces of endpoint Sobolev spaces]
 {Complemented Hilbert subspaces and dimension\\ in endpoint Sobolev spaces}
\author{Juliusz Pham}
\hypersetup{pdfauthor={Juliusz Pham}}
\date{}
\subjclass[2020]{Primary 46E35, 46B03. Secondary 42B15, 46B20, 47B07.}
\keywords{Endpoint Sobolev spaces, complemented subspaces,
operator factorization, Fourier multipliers, divergence equation}

\begin{document}
\begin{abstract}
We show that \(W^{k,1}(\T^n)\) contains a complemented copy of \(\ell_2\)
if and only if \(n\ge4\), for every positive integer \(k\).
We also prove that every complemented reflexive subspace of
\(W^{k,1}(\T^n)\) is isomorphic to a Hilbert space. We distinguish the dimensions
\(1,2,3\) and the range \(n\ge4\) even across different orders.
In particular, the formal inclusion \(\ell_2\hookrightarrow\ell_{201/100}\)
factors through every order in dimension three and through no order
in dimension two. The negative results combine localization by
Young measures with estimates for the Hessian of a convex function
along the tensor surface \(\omega\mapsto\omega^{\otimes k}\).
The positive results use signed blocks with controlled affine-section
integrals and bounded solutions of a divergence equation.
\end{abstract}
\maketitle

\section{Introduction}
\label{sec:intro}

Let \(X_{k,n}=W^{k,1}(\T^n)\) for integers \(k,n\ge1\), where
\(\T^n=\R^n/\Z^n\) carries normalized Haar measure. Denote by \(D^j\)
the symmetric tensor of all ordered derivatives of order \(j\),
with \(D^0f=f\). We use the sum of the \(L^1\) norms of these tensors,
with Euclidean tensor norms, on \(X_{k,n}\). Let
\(H_{k,n}=W^{k,2}(\T^n)\) and \(J_{k,n}:H_{k,n}\to X_{k,n}\) be
the natural inclusion. An operator \(U:E\to F\) factors through
\(J_{k,n}\) if \(U=AJ_{k,n}S\) for bounded linear maps
\(S:E\to H_{k,n}\) and \(A:X_{k,n}\to F\). Factoring through
\(X_{k,n}\) allows the first map to take values directly in \(X_{k,n}\).
We write \(E\cemb X\) if \(\Id_E\) factors through \(X\).

Kazaniecki, Pakosz and Wojciechowski \cite{KPW} proved a Schatten-class
result for invariant factorizations through \(W^{1,1}(\T^n)\) and
asked whether this space contains an infinite-dimensional complemented
Hilbert subspace. The theorem of Pe{\l}czy\'nski and Wojciechowski
on Paley projections \cite{PWpaley} gives a negative answer when
the projection commutes with translations. For the isotropic
smoothness diagram \(\{\alpha\in\N_0^n:|\alpha|\le k\}\), any
supporting hyperplane with no coordinate direction in its tangent
space exposes the origin or a face of total order \(k\). Thus
the mixed-parity condition in their theorem fails in every
coordinate section. The following results concern general bounded
linear operators.

\begin{theorem}\label{thm:main}
For every \(k,n\ge1\), the following hold over the real and complex fields.
\begin{enumerate}
\item[\textup{(i)}] \(X_{k,1}\simeq L^1(\T)\).
\item[\textup{(ii)}] For \(n\le3\) and any bounded operator
\(A:X_{k,n}\to H\) into a Hilbert space, \(AJ_{k,n}\) is compact.
Equivalently, every such \(A\) is completely continuous.
For \(n\ge4\), the identity of \(\ell_2\) factors through \(J_{k,n}\).
\item[\textup{(iii)}] Every complemented reflexive subspace of
\(X_{k,n}\) is isomorphic to a Hilbert space. In particular,
\(\ell_2\cemb X_{k,n}\) exactly when \(n\ge4\).
Every \(X_{k,n}\) contains an uncomplemented copy of \(\ell_2\).
\end{enumerate}
\end{theorem}

\begin{theorem}\label{thm:seqmain}
For \(2\le q<\infty\) let \(\iota_{2,q}:\ell_2\to\ell_q\) be the
formal inclusion.
\begin{enumerate}
\item[\textup{(i)}] For every \(k\ge1\), \(\iota_{2,q}\) does not
factor through \(X_{k,2}\) when \(2\le q\le201/100\).
\item[\textup{(ii)}] For every \(k\ge1\) and \(n\ge3\), \(\iota_{2,q}\)
factors through \(J_{k,n}\) whenever \(q>2\).
\end{enumerate}
Consequently, for all positive orders \(k,s\), one has
\(X_{s,n}\not\cemb X_{k,m}\) whenever \(n>m\) and \(m\le3\).
\end{theorem}

In particular the results distinguish dimensions \(1\), \(2\), \(3\)
and the range \(n\ge4\) by Banach-space invariants, even across
different orders. In dimensions at most three, every operator
between Hilbert spaces that factors through \(X_{k,n}\) is
compact, since the first map sends the Hilbert unit ball to a
relatively weakly compact set and the second is completely continuous.
For \(n\ge4\), Theorem~\ref{thm:main} gives a
noncompact Hilbert-space factorization through \(W^{1,1}(\T^n)\)
and thus a counterexample to the unrestricted Schatten-class
conjecture in \cite{KPW}. The negative result in dimension three
is already critical at the level of an angular integral. A bound
for the radial Hessian after smoothing is what makes the same
argument work on the tensor surface at arbitrary order.
The passage from \(k=1\) to higher \(k\) in the positive result
uses a factorization of \(J_{1,n}\) through \(J_{k,n}\).

Fedor Nazarov announced the failure of the Dunford--Pettis property
for the homogeneous spaces \(\dot W^{1,1}(\Omega)\) and
\(\dot{BV}(\Omega)\) in dimensions \(n\ge2\), reporting joint work
with Krystian Kazaniecki and Micha{\l} Wojciechowski
at Ohio State University \cite{KNW}.

\section{Localization, weak compactness, and the order of differentiation}
\label{sec:weak}

\subsection{Complemented copies in small cubes}\label{sec:cubes}

\begin{lemma}\label{lem:cubes}
For each \(k,n\) there exist bounded operators
\(b_i,d_i:X_{k,n}\to X_{k,n}\) and disjoint cubes
\(Q_i=c_i+r_iQ\) in a torus chart, where \(r_i\downarrow0\), such that
\[
 \supp b_i f\subset Q_i,\qquad d_i b_j=\delta_{ij}\Id,\qquad
 \sup_i\|b_i\|<\infty,\qquad
 \|d_i u\|_{X_{k,n}}\le C\int_{Q_i}|D^k u|.
\]
For each fixed \(i\), \(d_i\) is also bounded from \(L^1\) to \(L^1\).
The same formulas are bounded on \(H_{k,n}\) for fixed \(i\).
\end{lemma}

\begin{proof}
Choose \(\eta,\theta\in C_c^\infty(\R^n)\) with
\(\sum_{\ell\in\Z^n}\eta(y+\ell)=1\) and \(\theta=1\) on
\(\supp\eta\). For example \(\eta\) can be a convolution of the
indicator of a unit fundamental cube with a smooth kernel of mass one.
Choose a fixed cube \(Q\) containing both supports in its interior
and a smaller cube \(Q'\subset Q\) disjoint from \(\supp\theta\).
Fix a nonnegative smooth weight supported in \(Q'\) and positive
on an open ball. Define \(\Pi u\) as the polynomial of degree
at most \(k-1\) with the same weighted moments as \(u\) against all
polynomials of degree at most \(k-1\). The Gram matrix is invertible,
so \(\Pi\) is a projection bounded from \(L^1(Q)\) into this
finite-dimensional space.

For \(p=1,2\) one has
\(\|u-\Pi u\|_{W^{k,p}(Q)}\le C\|D^ku\|_{L^p(Q)}\).
Indeed, first subtract the polynomial that makes the unweighted
mean of each derivative of order \(<k\) zero on \(Q\). Its coefficients
are determined in descending order. Repeated Poincar\'e inequalities
bound the resulting \(W^{k,p}\) norm by the highest derivatives.
Applying \(I-\Pi\) preserves this estimate and removes the auxiliary
polynomial. The same argument works on a fixed connected bounded
Lipschitz domain with a Poincar\'e inequality.

With \(f_{\rm per}\) the periodic extension, set
\[
 b f=\theta f_{\rm per},\qquad
 d u=\Per\big(\eta(u-\Pi u)\big),\qquad
 \Per w(x)=\sum_{\ell\in\Z^n}w(x+\ell).
\]
In the periodization, the integrand is extended by zero outside \(Q\).
Then \(db=\Id\) since \(\Pi(bf)=0\). To place these maps in \(Q_i\), use
\[
 b_i f(x)=r_i^{k-n}(bf)((x-c_i)/r_i),\qquad
 d_i u=d\big(r_i^{n-k}u(c_i+r_i\,\cdot)\big).
\]
Extend \(b_i f\) by zero. Derivatives of order \(j\le k\) in \(b_i f\)
have \(L^1\) norm at most \(C r_i^{k-j}\|f\|_{X_{k,n}}\).
The estimate for \(u-\Pi u\) and change of variables give the bound on
\(d_i\). Disjointness proves the cross identities. The \(L^1\) bound
for fixed \(i\) follows from boundedness of \(\Pi\) on \(L^1\), and
the \(W^{k,2}\) bounds follow by the same fixed changes of scale.
\end{proof}

\begin{proposition}\label{prop:self}
For all positive integers \(k,n\),
\[
 X_{k,n}\simeq\ell_1(X_{k,n})\simeq W^{k,1}(\R^n).
\]
For any Banach space \(Y\), if \(S:X_{k,n}\to Y\) and
\(R:Y\to X_{k,n}\) are bounded and \(\Id-RS\) is weakly compact, then
\(X_{k,n}\cemb Y\). In particular, for fixed \(k\) and \(n<m\),
\(X_{k,n}\simeq X_{k,m}\) is equivalent to \(X_{k,m}\cemb X_{k,n}\).
\end{proposition}

\begin{proof}
The maps \((f_i)\mapsto\sum_i b_i f_i\) and \(u\mapsto(d_i u)_i\)
give \(\ell_1(X_{k,n})\cemb X_{k,n}\). The latter map is bounded
by disjointness and Lemma~\ref{lem:cubes}. Conversely \(X_{k,n}\)
is complemented as the first coordinate of this sum.
If \(H\simeq\ell_1(H)\) and \(F\cemb H\), write \(H\simeq F\oplus G\)
to get \(H\simeq\ell_1(F)\oplus\ell_1(G)\simeq H\oplus F\).
This is the absorption step in Pe{\l}czy\'nski's decomposition method.
Apply it first with \(H=\ell_1(X_{k,n})\) to the complementary
summand of \(H\) in \(X_{k,n}\). It follows that \(X_{k,n}\simeq H\).
Hence \(X_{k,n}\) also absorbs its complemented subspaces, and
mutual complemented embeddings with another space having the
same absorption property imply isomorphism.

For \(Y=W^{k,1}(\R^n)\), the maps \(b,d\) used in
Lemma~\ref{lem:cubes} give \(X_{k,n}\cemb Y\).
For the reverse embedding, send \(u\in Y\) to the sequence
\((\eta(y)u(\ell+y))_{\ell\in\Z^n}\), each entry regarded as
periodic on a fixed larger cube containing the two cutoff supports
in its interior. The norms are summable by finite overlap and
the product rule. Multiplying each periodic entry by
\(\theta(\cdot-\ell)\), translating, and summing recovers \(u\)
by the partition of unity. Dilation on the fixed cube identifies
its torus space with \(X_{k,n}\). Thus \(Y\cemb\ell_1(X_{k,n})
\simeq X_{k,n}\). Writing \(Y\simeq X_{k,n}\oplus F\) now gives
the Euclidean isomorphism by absorption in \(X_{k,n}\).

Let \(K=\Id-RS\) be weakly compact. The Dunford--Pettis criterion
makes \(D^kK\) of the unit ball uniformly integrable in \(L^1\).
Lemma~\ref{lem:cubes} gives \(\|d_i K b_i\|\to0\).
For sufficiently large \(i\), \(d_i RSb_i=\Id-d_iKb_i\)
is invertible, and \(Sb_i\) has left inverse
\((d_iRSb_i)^{-1}d_iR\). Finally
\(X_{k,n}\cemb X_{k,m}\) for \(n<m\) by ignoring and then
averaging over the extra coordinates. Absorption gives the last claim.
\end{proof}

\subsection{Uniform approximation of weakly compact sets}

\begin{lemma}\label{lem:weak}
For each relatively weakly compact \(C\subset X_{k,n}\) and every
\(\varepsilon>0\), there is \(M<\infty\) such that
\begin{equation}\label{eq:weak}
 C\subset J_{k,n}(M B_{H_{k,n}})+\varepsilon B_{X_{k,n}} .
\end{equation}
Consequently a bounded \(A:X_{k,n}\to Y\) is completely continuous
if and only if \(AJ_{k,n}\) is compact.
\end{lemma}

\begin{proof}
Use the cutoffs from Lemma~\ref{lem:cubes} to extend \(f\in C\)
to \(v=\theta f_{\rm per}\) on \(\R^n\). The extension is bounded
and linear, and all the extended functions have common compact
support. The families of derivatives through order \(k\) are
uniformly integrable by the Dunford--Pettis weak compactness criterion.
Write \(G_v=\sum_{j=0}^k|D^jv|\). Higher-order Lipschitz truncation
\cite[Proposition 2.7]{GRS} gives \(v_\lambda\) with
\[
 \|D^k v_\lambda\|_\infty\le C\lambda,\qquad
 \|v-v_\lambda\|_{W^{k,1}(\R^n)}
 \le C\int_{\{G_v>\lambda\}}G_v .
\]
The error tends to zero uniformly over the family. At fixed \(\lambda\),
the derivatives of \(v_\lambda\) through order \(k\) are uniformly
bounded on \(Q\). Descending induction uses their \(L^1(Q)\) bounds
and \(\|w\|_{L^\infty(Q)}\le |Q|^{-1}\|w\|_{L^1(Q)}
+\operatorname{diam}(Q)\|\nabla w\|_{L^\infty(Q)}\).
Thus the periodizations of \(\eta v_\lambda\) are bounded in
\(H_{k,n}\), and approximate \(f=\Per(\eta v)\) uniformly in \(X_{k,n}\).

If \(A\) is completely continuous, use weak compactness of the Hilbert
ball to get compactness of \(AJ_{k,n}\). Conversely, \eqref{eq:weak}
makes \(A(C)\) totally bounded whenever \(AJ_{k,n}\) is compact.
This gives complete continuity by the sequential characterization
of weak compactness.
\end{proof}

If \(P:X_{k,n}\to E\) is a projection onto a reflexive subspace,
apply \eqref{eq:weak} to \(B_E\) and take \(\varepsilon\|P\|<1/2\).
It gives \(B_E\subset PJ_{k,n}(M B_{H_{k,n}})+\frac12 B_E\).
Successive approximation of the remainders yields surjectivity
of \(PJ_{k,n}\). Hence \(E\) is isomorphic to a Hilbert quotient,
which proves the first assertion of Theorem~\ref{thm:main}(iii).

\subsection{Raising the order}

\begin{lemma}\label{lem:order}
For \(1\le a\le k\), \(J_{a,n}\) factors through \(J_{k,n}\).
\end{lemma}

\begin{proof}
For \(r=k-a>0\) and \(\xi\in\Z^n\setminus\{0\}\), define \(L_i\) by
the symbol
\[
 \frac{\overline{(2\pi\mathrm i\xi_i)^r}}
      {\sum_{\nu=1}^n|2\pi\xi_\nu|^{2r}} .
\]
Set its zero mode to zero. The denominator is comparable to
\(|\xi|^{2r}\), so Plancherel gives bounded maps
\(L_i:H_{a,n}\to H_{k,n}\). The maps \(\partial_i^r:X_{k,n}\to X_{a,n}\)
are bounded and \(h=\int h+\sum_i\partial_i^r L_i h\).
Apply \(b_0,\ldots,b_n\) from Lemma~\ref{lem:cubes} to the constant
term and the \(n\) lifted functions and sum. On the \(X_{k,n}\)
side apply \(d_0+\sum_i\partial_i^r d_i\). The cross identities
give \(J_{a,n}=VJ_{k,n}U\), with \(U\) and \(V\) the two maps just
constructed. For \(r=0\) take identities.
\end{proof}

\section{A local martingale inequality}

We work with real scalars through Section~\ref{sec:construction}.
For fixed \(k,n\), put \(V=\Sym^k(\R^n)\) with its Euclidean tensor
norm, and \(v(\omega)=\omega^{\otimes k}\) on \(S^{n-1}\).
Write \(\dot H_{k,n}\) for the mean-zero Hilbert space with
norm \(\|D^kf\|_2\). At \(p=1,2\), the full \(W^{k,p}\) norm on
the torus is equivalent to \(|\int f|+\|D^kf\|_p\) by repeated
Poincar\'e inequalities. A smooth even real function \(m\) on the
sphere defines a Fourier multiplier \(M_m\) with symbol
\(m(\xi/|\xi|)\) for \(\xi\ne0\) and zero at the origin.
These multipliers are bounded on \(L^4\) by the Mihlin theorem
and de Leeuw's restriction theorem \cite{Stein,deLeeuw}.
One can cut off the Euclidean symbol near zero before restriction.

\begin{lemma}\label{lem:martlocal}
Suppose \(2\le q<\infty\) and linear functionals \(\Lambda_j\)
on \(X_{k,n}\) satisfy
\begin{equation}\label{eq:Lam}
 \|(\Lambda_j(f))_j\|_{\ell_q}\le K\|D^k f\|_1,\qquad
 \inf_j\|\Lambda_j\|_{\dot H_{k,n}^{\,*}}>0.
\end{equation}
Fix a countable \(\mathbb Q\)-algebra of smooth even symbols containing the even
polynomials with rational coefficients. There is a nonzero finite
positive even measure \(\mu\) on \(S^{n-1}\). For each finite family
\(\mathcal A\) in this algebra, there is a tuple \(Y=(Y^m)_{m\in\mathcal A}\)
with values in \(V^{\mathcal A}\), with finite fourth moments, such that
\begin{equation}\label{eq:cov}
 \E Y^m=0,\qquad C_m:=\E(Y^m\otimes Y^m)
   =\int m^2 v\otimes v\,\dd\mu,\qquad
 \beta_m:=\int m\,\dd\mu .
\end{equation}
For independent copies \(Y_\ell\) of \(Y\) and all bounded real
\(b_{\ell,m}\) measurable with respect to the preceding copies,
\begin{equation}\label{eq:mart}
 \left(\sum_{\ell=1}^N\left|\sum_m\beta_m\E b_{\ell,m}\right|^q\right)^{1/q}
 \le K\,\E\left|\sum_{\ell=1}^N\sum_m b_{\ell,m}Y_\ell^m\right| .
\end{equation}
The measure is common to all families. In dimension two, suppose
at each dyadic \(\delta\le1/8\) the algebra includes \(O(\delta^{-1})\)
filters with derivatives through order three bounded by \(C\delta^{-3}\)
on the unit annulus. The laws can be chosen with
\(\max_m\E|Y^m|^4\le C_*\delta^{-36}\) for those filters, with \(C_*\)
common to the scales.
\end{lemma}

\begin{proof}
Represent \(\Lambda_j(f)=\int B_j\cdot D^kf\) by Hahn--Banach
with \(\|B_j\|_\infty\le K\). Project \(B_j\) orthogonally onto the
closed \(L^2\) range of \(D^k\), giving \(F_j\). The projection
has symbol \(v(\omega)\otimes v(\omega)\) off the origin and zero
at the origin, and is bounded on \(L^4\).
The \(F_j\) are weakly null in \(L^2\) by the first inequality
in \eqref{eq:Lam}. Their \(L^2\) norms are bounded below by its second
inequality. Approximate \(F_j\) in \(L^4\) to within \(2^{-j}\)
by a smooth field \(G_j=D^ku_j\) from the same range using
Fej\'er convolution. Take \(\int u_j=0\), and write
\(G_j^m=M_mG_j=D^ku_j^m\). For fixed \(m\), the fields \(G_j^m\)
are bounded in \(L^4\) and weakly null in \(L^2\), and
\(u_j^m\to0\) in \(W^{k-1,2}\) by compactness.

By diagonal extraction each finite tuple of \(G_j^m\) generates a
Young measure \(\nu_x\), with consistent laws under restriction.
The \(L^4\) bounds give finite fourth moments almost everywhere
and convergence of continuous tests with at most quadratic growth
weakly in \(L^1\) \cite{Young}. Let \(\E_x\) denote expectation
for the law at \(x\). Weak convergence gives \(\E_xY^m=0\).

The quadratic moments can be identified by the usual commutator
argument for microlocal defect measures \cite{Gerard,Tartar}.
Set \(z_j=(-\Delta)^{k/2}u_j\), so \(G_j=Pz_j\), where \(P\)
has symbol \(\mathrm i^k v(\omega)\) off zero and \(P^*G_j=z_j\).
Thus \(z_j\) is bounded in \(L^4\) and weakly null in \(L^2\), with
\(\|z_j\|_2=\|G_j\|_2\). Extract weak \(L^2\) limits \(h_a\) of
\(z_jM_a z_j\) for every \(a\) in the countable algebra.
The commutators of \(P,P^*,M_a\) with multiplication by a smooth
spatial weight are compact on \(L^2\). For a character this follows
because the symbol differences at \(\xi+\ell\) and \(\xi\) vanish
as \(|\xi|\to\infty\). Uniform approximation by trigonometric
polynomials proves the assertion for smooth weights.
For real smooth \(\psi\) it follows that
\(\int\psi^2 h_a=\lim_j\langle M_a(\psi z_j),\psi z_j\rangle\).
Consequently \(|h_a|\le\|a\|_\infty h_1\), and \(h_a\ge0\) when
\(a\ge0\). Countability and uniform density of the even polynomials
extend \(a\mapsto h_a(x)\) almost everywhere to a positive
functional on the continuous even functions. Its representing
measure \(\mu_x\) on \(S^{n-1}/\{\pm1\}\) is lifted symmetrically
to \(S^{n-1}\), and
\(\int\mu_x(S^{n-1})\,dx=\lim_j\|G_j\|_2^2>0\).
Moving the multipliers through \(\psi\) in the same way gives
\begin{equation}\label{eq:localmom}
 \E_x(Y^1\cdot Y^m)=\int m\,\dd\mu_x,\qquad
 \E_x(w\cdot Y^m)^2=\int m^2(w\cdot v)^2\,\dd\mu_x .
\end{equation}
The scalar symbols in the localized pairings are \(m\) and
\(m^2(w\cdot v)^2\), since the phase \(\mathrm i^k\) cancels.
For the second identity start with tensors with rational entries
and pass to all \(w\) by continuity. Include \(1\) in the tuples
when using the first identity.

Fix \(N,\mathcal A\), and write \(Y_j(x)=(G_j^m(x))_{m\in\mathcal A}\).
For a nonnegative smooth weight \(\varphi\) and smooth bounded
history functions with bounded derivatives, apply \eqref{eq:Lam} to
\[
 f=\varphi\sum_{\ell=1}^N\sum_{m\in\mathcal A}
    b_{\ell,m}(Y_{j_1},\ldots,Y_{j_{\ell-1}})u_{j_\ell}^m .
\]
Keep coordinates \(j_1,\ldots,j_N\) and take limits in the order
\(j_N\to\infty,\ldots,j_1\to\infty\). Derivatives falling on the
coefficient leave at most \(k-1\) derivatives on \(u_{j_\ell}^m\),
so their \(L^2\) norm tends to zero as \(j_\ell\to\infty\) with the
earlier indices fixed. This also makes their pairings with \(F_{j_i}\)
negligible by the uniform \(L^2\) bound. For the leading terms,
the pairing of \(F_{j_i}\) with
\(\varphi b_{\ell,m}G_{j_\ell}^m\) tends to zero when \(i\ne\ell\),
by weak convergence of the field with later index.
When \(i=\ell\) replace \(F_{j_i}\) by \(G_{j_i}\) and use the
first identity of \eqref{eq:localmom}.

Successive Young measure limits yield independent copies of \(\nu_x\)
at fixed \(x\). For products of bounded continuous tests of the
separate tuples, this follows by successive weak-star limits.
Finite sums of such products approximate continuous tests on
compact boxes. The uniform \(L^4\) bounds control tails for the
linear-growth norm test and the quadratic-growth diagonal pairing.
We obtain
\[
 \left\|\left(\int\varphi(x)\sum_m
    \Big(\int m\,\dd\mu_x\Big)\E_x b_{\ell,m}\,dx\right)_{\ell=1}^N
       \right\|_{\ell_q}
 \le K\int\varphi(x)\E_x\left|\sum_{\ell,m} b_{\ell,m}Y_\ell^m\right|dx.
\]
Lebesgue differentiation gives \eqref{eq:mart} almost everywhere.
Use countably many finite families, lengths, and dense smooth
history tests to obtain a common full-measure set. Bounded
measurable coefficients follow by \(L^1\) approximation in the
history law. Independence bounds the error on the right by a sum
of terms \(K\E_x|\Delta b_{\ell,m}|\,\E_x|Y^m|\).

For the quantitative assertion, the Mihlin bound is at most
\(C\delta^{-8}\) on \(L^4\) for each of the stated filters.
By truncating the fourth-power test in the Young measure limit,
\(\int\E_x|Y^m|^4\,dx\le C\delta^{-32}\).
The set where any of the \(O(\delta^{-1})\) moments exceeds
\(\delta^{-36}\) has measure \(O(\delta^3)\).
Borel--Cantelli on the dyadic scales gives the required
point-dependent constant almost everywhere. Choose \(x\) in the
common full-measure set with \(\mu_x(S^{n-1})>0\), and use the
laws and measures at this point.
\end{proof}

We apply the lemma in two settings. If a bounded
\(A:X_{k,n}\to H\) has \(AJ_{k,n}\) noncompact, then the restriction
\(B\) to \(\dot H_{k,n}\) is noncompact. Choose an orthonormal
sequence \(e_j\) in an infinite-dimensional spectral subspace of
\(BB^*\) bounded away from zero. The functionals
\(\Lambda_j(f)=\langle A(f-\int f),e_j\rangle\) satisfy
\eqref{eq:Lam} with \(q=2\), using \(\inf_j\|B^*e_j\|>0\).

If \(AS=\iota_{2,q}\) factors through \(X_{k,n}\), take
\(\Lambda_j(f)=(A(f-\int f))_j\). The first part of \eqref{eq:Lam}
holds, and \(\Lambda_j(Se_j)\to1\) since the means of \(Se_j\) are
bounded and \((A1)_j\to0\). The image \(S(B_{\ell_2})\) is
relatively weakly compact. Lemma~\ref{lem:weak}, with a fixed
sufficiently small error, gives witnesses to the lower bound
in \eqref{eq:Lam} in a common bounded ball of \(\dot H_{k,n}\),
after subtracting their means and discarding finitely many indices.

\section{Convexity and the negative results}

\subsection{Support functions from the martingale inequality}

Fix a finite family in Lemma~\ref{lem:martlocal}. Put \(p=q/(q-1)\)
and, for \(s\in(1/2,1)\), let \(d_j=(1-s^p)^{1/p}s^{j-1}\).
Thus \(\|(d_j)\|_{\ell_p}=1\).
On the space of finite sums \(\sum_{j,m} b_{j,m}Y_j^m\) the
rule sending a sum to \(\sum_{j,m}d_j\beta_m\E b_{j,m}\) defines
a functional of norm at most \(K\) in \(L^1(\Omega;V)\), by
\eqref{eq:mart} and H\"older's inequality. By Hahn--Banach extend
it and represent it by \(Z_0\in L^\infty(\Omega;V)\) with
\(\|Z_0\|_\infty\le K\). Set \(\gamma=(2+2K)^{-1}\).
On the countable product space, let \(B_s(c)\), \(0\le c\le2\gamma\),
be the set of means of all \(|Z|\le1\) with
\[
 \E(Z\cdot bY_j^m)=c\,d_j\beta_m\E b
 \quad\text{for every }j,m\text{ and bounded history function }b.
\]
These sets are nonempty by taking \(cZ_0\), and weak-star
compactness gives compact convex sets of means. Mixing an element
of \(B_s(s\gamma)\) with one of \(B_s(2\gamma)\) with weight
\((1-s)/(2-s)\) on the latter shows
\[
 B_s(s\gamma)\subset B_s(\gamma)+2(1-s)B_V .
\]
For a \(Z\) admissible at \(c=\gamma\), \(\E[Z\mid Y_1]\) takes
values in \(B_s(s\gamma)\) almost surely. In the constraint at
\(j+1\), take a history of the form \(a(Y_1)b(Y_2,\ldots,Y_j)\)
and condition on \(Y_1\). The tail has the original product
law and \(d_{j+1}=sd_j\). A countable history algebra and the
monotone class theorem give all the constraints on one full-measure set.

Let \(h_s\) be the support function of \(B_s(\gamma)\).
It is convex, positively homogeneous and \(1\)-Lipschitz.
Choose \(Z\) attaining \(h_s(u)=u\cdot\E Z\), and test its
conditional mean in the direction \(u+\lambda tY_1^m\).
Using the first constraint on \(Z\) gives
\begin{equation}\label{eq:support}
 h_s(u)+\lambda t\gamma d_1\beta_m
 \le \E h_s(u+\lambda tY^m)+2(1-s)\E|u+\lambda tY^m|
 \qquad(\lambda\in\R,\ t>0).
\end{equation}

Take a nonnegative smooth mollifier \(\rho_\varepsilon\) on \(V\)
of mass one supported in the ball of radius \(\varepsilon\).
For \(q=2\), choose \(t=\sqrt{1-s^2}=d_1\). Convolve
\eqref{eq:support} before expanding to second order and dividing
by \(t^2\). The first-order term vanishes by \(\E Y^m=0\).
The third derivatives of \(h_s*\rho_\varepsilon\) are uniformly
bounded at fixed \(\varepsilon\), and \(Y^m\) has a finite third
moment. Along a locally uniform limit as \(s\uparrow1\) we get
\[
 \lambda\gamma\beta_m
 \le |u|+\varepsilon+\tfrac12\lambda^2
                   \tr\big(C_m D^2(h*\rho_\varepsilon)(u)\big).
\]
Exhaust the algebra by finite families and take a further
locally uniform limit of their functions \(h\). The \(1\)-Lipschitz
bound and \(h(0)=0\) give compactness. The mollified derivatives
converge on compact sets. Thus a single convex positively homogeneous
\(h\) satisfies the displayed bound for every \(m\) in the algebra.
For a symmetric matrix \(Q\), write \(Q[w]=w\cdot Qw\), and
put \(Q_\varepsilon=D^2(h*\rho_\varepsilon)\). Optimizing over
\(\lambda\) gives
\[
 \left(\int m\,\dd\mu\right)^2
 \le 2\gamma^{-2}(|u|+\varepsilon)
                      \int m^2 Q_\varepsilon(u)[v(\omega)]\,\dd\mu(\omega).
\]
Uniform density extends this to continuous even \(m\). If \(b(\omega)
=Q_\varepsilon(u)[v(\omega)]\), take \(m=(b+\delta)^{-1}\) and
use \(m^2b\le m\) followed by monotone convergence as \(\delta\downarrow0\).
We conclude that
\begin{equation}\label{eq:inverse}
 \int\frac{\dd\mu(\omega)}{Q_\varepsilon(u)[v(\omega)]}
 \le 2\gamma^{-2}(|u|+\varepsilon).
\end{equation}

\subsection{The radial and tangential Hessians}

\begin{lemma}\label{lem:radial}
Let \(h\) be convex, positively homogeneous and \(1\)-Lipschitz on
a finite-dimensional Euclidean space. For
\(Q_\varepsilon=D^2(h*\rho_\varepsilon)\),
\[
 a_\varepsilon(u):=\varepsilon^{-1}Q_\varepsilon(u)[u]
 \longrightarrow0\quad\text{at every }u,\qquad
 0\le a_\varepsilon(u)\le C_\rho.
\]
\end{lemma}
\begin{proof}
The distributional Hessian of \(h\) is a positive matrix-valued
measure. Differentiating Euler's identity gives \((D^2h)(y)y=0\)
as a measure identity. Thus in the convolution defining
\(Q_\varepsilon(u)[u]\) one can replace \(u\) in both slots by \(u-y\).
Writing \(h_{u,\varepsilon}(z)=(h(u+\varepsilon z)-h(u))/\varepsilon\)
and changing variables gives
\[
 a_\varepsilon(u)
   =\sum_{i,j}\left\langle\partial_i\partial_j h_{u,\varepsilon},
                     z_i z_j\rho(-z)\right\rangle .
\]
The convex difference quotients converge locally uniformly to the
right directional derivative at \(u\), by their common Lipschitz
bound. This derivative is convex and positively homogeneous in \(z\),
so its Hessian annihilates \(z\). Passing to the distributional limit
gives convergence to zero. Moving the two derivatives to the fixed
test and using \(|h_{u,\varepsilon}(z)|\le |z|\) gives the uniform bound.
\end{proof}

The next estimates hold for any smooth \(v:S^{n-1}\to S(V)\).
For \(g=h*\rho_\varepsilon\) and an orthonormal tangent frame
\((e_i)\), set
\[
 F_\varepsilon(\theta)
  =\sum_i D^2g(v(\theta))[D v(\theta)e_i]\ge0 .
\]
The chain rule for the Laplace--Beltrami operator gives
\(\Delta_{S^{n-1}}(g\circ v)=F_\varepsilon+
\nabla g(v)\cdot\Delta_{S^{n-1}}v\).
Integration against normalized surface measure \(\sigma\)
therefore gives \(\int F_\varepsilon\dd\sigma\le C_v\).
Also \(\|D^2g\|_\infty\le C_\rho/\varepsilon\).
For \(r=d(\theta,\omega)<1\), expand \(v(\omega)\) along the
short geodesic as \(v(\theta)+Dv(\theta)\zeta+O_v(r^2)\), with
\(|\zeta|=r\). Positivity of the Hessian and Lemma~\ref{lem:radial} give
\begin{equation}\label{eq:tangent}
 D^2g(v(\theta))[v(\omega)]
 \le C_v\left(\varepsilon a_\varepsilon(v(\theta))+
           r^2 F_\varepsilon(\theta)+r^4/\varepsilon\right).
\end{equation}

\subsection{The Hilbert obstruction}

Suppose \eqref{eq:Lam} holds with \(q=2\) and \(n=2\) or \(3\).
Apply \eqref{eq:inverse} at \(u=v(\theta)\). On the annulus
\(\sqrt\varepsilon/L\le r\le\sqrt\varepsilon\), \(L\ge2\),
\eqref{eq:tangent} gives
\[
 \int_{\sqrt\varepsilon/L\le d(\theta,\omega)\le\sqrt\varepsilon}
     \frac{\dd\mu(\omega)}{d(\theta,\omega)^2}
 \le C\big(1+F_\varepsilon(\theta)+L^2 a_\varepsilon(v(\theta))\big).
\]
Integrate against \(\sigma\) in \(\theta\). In dimension three,
Tonelli and polar coordinates about \(\omega\) bound the left side
below by \(c\mu(S^2)\log L\). For each fixed \(L\),
\(\int a_\varepsilon(v(\theta))\,\dd\sigma(\theta)\to0\)
by dominated convergence. The other terms have a bound independent
of \(L\). Letting \(L\to\infty\) gives a contradiction.
In dimension two, fixing \(L=2\) already gives a lower bound
of order \(\mu(S^1)\varepsilon^{-1/2}\), also impossible.
The reduction preceding this section proves compactness of
\(AJ_{k,n}\) in both dimensions. Lemma~\ref{lem:weak} then gives
the claimed complete continuity.

\begin{remark}[The first-order angular integral]
For \(k=1\) the tangential quadratic form of the Euclidean norm
at \(e\in S^{n-1}\) is \(a_e(\omega)=1-(e\cdot\omega)^2\).
The optimal normalized filter for this quadratic cost is computed
by weighted Cauchy--Schwarz:
\[
 \inf_{\int m\,\dd\mu=1}\int a_e m^2\,\dd\mu
              =\left(\int a_e^{-1}\,\dd\mu\right)^{-1}.
\]
Here one can take smooth even filters and use normalized
\((a_e+\delta)^{-1}\) to approach the infimum, with the convention
that the reciprocal of an infinite integral is zero.
For invariant probability measure \(\sigma\), the cutoff reciprocal
\(\int(a_e+\delta^2)^{-1}\dd\sigma\) grows as \(\delta^{-1}\) in
dimension two and as \(\log(1/\delta)\) in dimension three.
For \(n\ge4\),
\[
 \int_{S^{n-1}}a_e^{-1}\,\dd\sigma
 =\frac{\int_{-1}^1(1-t^2)^{(n-5)/2}\,dt}
        {\int_{-1}^1(1-t^2)^{(n-3)/2}\,dt}
 =\frac{n-2}{n-3}.
\]
The ratio follows by integrating the derivative of
\(t(1-t^2)^{(n-3)/2}\). In fact, for any norm \(N\)
smooth off zero and satisfying \(N(u)\ge c|u|\), take a
minimum \(e\) of \(N\) on the sphere. The second derivative at
this minimum along a great circle gives
\(D^2N(e)[\omega]\ge c a_e(\omega)\), using the radial kernel
of the Hessian. Consequently when \(\mu=\sigma\) in \(n\ge4\),
the normalized quadratic cost for this norm is at least
\(c(n-3)/(n-2)\) at some direction \(e\).
\end{remark}

\subsection{A planar obstruction above the Hilbert exponent}

Assume \eqref{eq:Lam} with \(n=2\) and \(q=201/100\).
Partition \(S^1/\{\pm1\}\) into arcs \(I_i\) of length comparable
to a dyadic \(\delta\). Choose smooth \(0\le m_i\le1\), equal to
one on \(I_i\), supported in its \(\delta\)-neighborhood with
derivatives through order three bounded by \(C\delta^{-3}\).
Apply Lemma~\ref{lem:martlocal}, including these countably many
filters in the algebra. On each scale use their finite family in
\eqref{eq:support}. Put
\[
 \varepsilon=\delta^2,\quad t=\delta^{40},\quad s=1-t^2,\qquad
 w=d_1/t\asymp t^\vartheta,\quad
 \vartheta=2/p-1=1/201 .
\]
Set \(g=h_s*\rho_\varepsilon\) and \(Q=D^2g\). Convolution and
Taylor expansion in \eqref{eq:support} give
\begin{align}
 \lambda\gamma w\beta_m
 &\le 2\big(|u|+\varepsilon+|\lambda|t\,\E|Y^m|\big)
     +\tfrac12\lambda^2\tr(C_m Q(u)) \notag\\
 &\hspace{18mm}+C|\lambda|^3t\varepsilon^{-2}\E|Y^m|^3 .
 \label{eq:tay}
\end{align}
Write \(\beta_i=\beta_{m_i}\). Since \(\sum_i\beta_i\ge\mu(S^1)\)
and there are \(O(\delta^{-1})\) arcs, there is \(b_0>0\) such that
the indices with \(\beta_i\ge b_0\delta\) account for at least
\(\mu(S^1)/2\). For each such index put
\(\lambda=10/(\gamma w\beta_i)\) and take \(u=v(\theta)\), with
\(\theta\in I_i\). Now
\[
 |\lambda|\lesssim \delta^{-1-40\vartheta},\qquad
 \E|Y^{m_i}|\lesssim\delta^{-9},\qquad
 \E|Y^{m_i}|^3\lesssim\delta^{-27}.
\]
The linear error in \eqref{eq:tay} is \(O(\delta^{30-40\vartheta})\)
and the cubic error is \(O(\delta^{6-120\vartheta})\).
They tend to zero, so
\(\tr(C_{m_i}Q(v(\theta)))\gtrsim w^2\beta_i^2\).

For \(\omega\in\supp m_i\), its projective distance from \(\theta\)
is \(O(\delta)\). We may choose the nearer representative since
\(v(-\omega)=(-1)^k v(\omega)\) and its quadratic pairing is unchanged.
Apply \eqref{eq:tangent} with the uniform bound
\(a_\varepsilon\le C_\rho\), which holds for every \(h_s\).
It gives
\[
 \tr(C_{m_i}Q(v(\theta)))\lesssim_k
           \beta_i\delta^2(1+F_\varepsilon(\theta)),
\]
using \(m_i^2\le m_i\). Integrate the two bounds over the disjoint
arcs with \(\beta_i\ge b_0\delta\), using representatives in an
interval of length \(\pi\). The integral of \(F_\varepsilon\)
on the full sphere is uniformly bounded. Thus
\(\delta w^2\mu(S^1)\lesssim\delta^2\), whereas
\(w^2/\delta\asymp\delta^{80/201-1}\to\infty\).
This proves the obstruction at \(q=201/100\). Composition with
the formal inclusion \(\ell_q\hookrightarrow\ell_{201/100}\)
gives the result for the entire stated range.

\section{Signed blocks and positive factorizations}\label{sec:construction}

The positive construction uses the same source of a divergence
equation in many directions. We first arrange cancellation of
averages on affine sections.

\begin{lemma}\label{lem:signs}
Let \(1\le d<n\) and \(0<\alpha<d/2\). There are arbitrarily
large integer periods \(N\) and real smooth functions \(\Phi_N\)
on \(\R^n/(N\Z)^n\) such that \(h_N=\Delta\Phi_N\) satisfies
\[
 \|h_N\|_\infty+\|\nabla h_N\|_\infty+\|\nabla\Phi_N\|_\infty\le C,
 \qquad N^{-n}\int_{[0,N]^n}h_N^2=c_0>0.
\]
Let \(B_{r,F}\) average over a \(d\)-dimensional cube of side \(r\)
in a \(d\)-plane \(F\), in any orthonormal frame. Uniformly in the
plane and frame,
\begin{equation}\label{eq:av}
 \|B_{r,F}h_N\|_\infty+\|B_{r,F}\nabla\Phi_N\|_\infty
 \le C_\alpha r^{-\alpha}\qquad(1\le r\le N).
\end{equation}
\end{lemma}

\begin{proof}
Fix a nonzero \(\phi\in C_c^\infty((0,1)^n)\).
Place a signed translate of \(\phi\) in every unit lattice cell
of an integer block of side \(L\). Use the same signs for
\(\Delta\phi,\partial_1\phi,\ldots,\partial_n\phi\). Let \(D_L\)
be the largest absolute integral of these signed profiles,
extended by zero outside the block, over all affine
\(d\)-dimensional rectangular boxes. The boxes can have
unequal side lengths.

Tile a block of side \(ML\) by copies of the old block, and
multiply each copy by an independent random sign. For any fixed
box and profile the integral is a Rademacher sum of coefficients
bounded by \(D_L\). At most \(C_n M^d\) cells meet the affine
plane of the box. Their union lies in a tube of width \(C_n L\)
about the plane and in a ball of radius \(C_n ML\), and has volume
at most \(C_n L^{n-d}(ML)^d\). The variance proxy of the sum is
therefore at most \(C_n M^d D_L^2\).

Write \(S=ML\). There is a family of \((C(1+S))^C\) test boxes
that approximates all the integrals to within \(1\), independently
of the signs. Clip the side intervals to the projections of the
large block on the frame axes. For a box meeting the block, its
new origin and side lengths are bounded by \(CS\). With parameters
given by the origin, frame and lengths, perturbing the parameters
by \(a\le1\) moves the parametrization over \([0,1]^d\) by at most
\(CSa\), and changes the product of the lengths by at most
\(CS^{d-1}a\). The signed profiles have uniformly bounded Lipschitz
norms. Thus a net of spacing \(c(1+S)^{-d-2}\) in the bounded
parameter set suffices. The exponential bound for a Rademacher
sum and the union bound give a choice of the signs with
\[
 D_{ML}\le C M^{d/2}\sqrt{\log(2+ML)}\,D_L+1 .
\]
This recursive use of signed copies is adapted from
Iosevich and Kolountzakis \cite{IK}.

Choose \(\beta>d/2\) and \(\gamma>0\) such that
\((1+\gamma)\beta<d-\alpha\), and set
\(L_{j+1}=L_j\lceil L_j^\gamma\rceil\).
For large enough \(L_0\) the coefficient of \(D_{L_j}\)
is at most \(\lceil L_j^\gamma\rceil^\beta/2\).
Induction gives \(D_{L_j}\le C_0 L_j^\beta\).
Periodize the block of side \(N=L_J\). At each level \(j\le J\)
its periodic extension is tiled by signed copies of the level-\(j\)
block. A cube of side \(L_{j-1}\le r\le L_j\) meets only a bounded
number of these blocks. Its integral is at most \(C D_{L_j}\),
which is \(O(r^{(1+\gamma)\beta})\). For \(r\le L_0\) use the
uniform supremum bound. Dividing by \(r^d\) proves \eqref{eq:av}.
The other assertions follow from the disjoint supports and
\(c_0=\int_{(0,1)^n}(\Delta\phi)^2>0\).
\end{proof}

For \(u\in F\), the field
\(\mathcal L_u f(x)=u\int_0^1 f(x+tu)\,dt\) has divergence
\(f(x+u)-f(x)\) and takes values in \(F\).
Averaging \(-\mathcal L_u h_N\) on the unit cube gives a field
of norm \(O(1)\) with divergence \(h_N-B_{1,F}h_N\).
Dividing the cube of side \(2r\) into translates of the cube
of side \(r\) gives a field with divergence
\(B_{r,F}h_N-B_{2r,F}h_N\), of norm at most
\(Cr\|B_{r,F}h_N\|_\infty\). These fields have mean zero
and take values in \(F\).
Summing dyadically up to \(L\le N\), and adding
\(B_{L,F}\nabla\Phi_N\), gives a mean-zero smooth field
\(V_{N,L,F}\) with
\begin{equation}\label{eq:trans}
 \dv V_{N,L,F}=h_N,\qquad
 \|P_{F^\perp}V_{N,L,F}\|_\infty\le C_\alpha L^{-\alpha},
 \qquad
 \|V_{N,L,F}\|_\infty\le
 \begin{cases}
 C_\alpha& \alpha>1,\\
 C_\alpha L^{1-\alpha}&\alpha<1 .
 \end{cases}
\end{equation}

\subsection{Gluing divergence solutions}

Take \(n=3\) or \(4\), \(d=n-1\), and \(p=q/(q-1)\).
When \(n=4,q=2\), use \(1<\alpha<3/2\) and put \(b=0\).
For \(n=3,q>2\), choose \(2/q<\alpha<1\) and put
\(b=(1-\alpha)/\alpha\). In each case
\begin{equation}\label{eq:exp}
                        2-2b(p-1)\ge p .
\end{equation}
For \(j\ge1\) use the levels \(\eta=1,2^{-1},\ldots,2^{-j}\).
For each level choose a dyadic \(L\asymp_\alpha\eta^{-1/\alpha}\)
large enough that \(C_\alpha L^{-\alpha}\le\eta\). Choose
one period \(N_j\) exceeding every such \(L\) at step \(j\).
For each level take a finite \(\eta^{1+b}\)-net of
unit vectors \(v\) and use \eqref{eq:trans} with \(F=v^\perp\).
Rescale to the unit torus by \(x\mapsto N_j x\), and convolve
the source and all fields at step \(j\) with one nonnegative
product Fej\'er kernel. Taking the degree sufficiently high
gives real trigonometric polynomials \(g_j,V_{j,\eta,v}\) of mean
zero such that
\begin{align}
 &\|g_j\|_\infty\le C,\quad
 \|\nabla g_j\|_\infty\le CN_j,\quad \|g_j\|_2^2\ge c_0/2,\label{eq:gj}\\
 &\dv V_{j,\eta,v}=N_jg_j,\quad
 \|V_{j,\eta,v}\|_\infty\le C\eta^{-b},\quad
 \|v\cdot V_{j,\eta,v}\|_\infty\le\eta.\label{eq:vj}
\end{align}
The estimates follow from \eqref{eq:trans} and the preservation
of the supremum bounds under convolution.

\begin{lemma}\label{lem:glue}
There exist integers \(\lambda_j\ge1\) for which the spectra of
\(g_j(\lambda_j\cdot)\) are disjoint and the following holds.
For any finite real sequence \((a_j)\) of \(\ell_p\)-norm at
most \(1\) there is a smooth \(H\) with
\[
 \dv H=\sum_j a_j\lambda_j N_j g_j(\lambda_j\cdot),
 \qquad \|H\|_\infty\le C .
\]
The constant and the frequencies are independent of the sequence.
\end{lemma}
\begin{proof}
Start with \(H_0=0\). At step \(j\), take a level \(\eta\) between
\(\max(2^{-j},|a_j|^{p-1})\) and twice that number.
Suppress \(j,\eta\) in the notation for the fields. Take smooth
nonnegative weights \(\chi_v(z)\) summing to one such that, for
\(|z|\ge2\eta^{1+b}\), \(\chi_v(z)>0\) implies
\(|v-z/|z||\le2\eta^{1+b}\).
A partition of unity on the sphere and a radial cutoff give
such weights, constant near zero. For \(H_-=H_{j-1}\), set
\(G(x,y)=\sum_v\chi_v(H_-(x))V_v(y)\). By \eqref{eq:vj},
\[
 \|G\|_\infty\le C\eta^{-b},\qquad
 |H_-(x)\cdot G(x,y)|\le C\eta(1+|H_-(x)|).
\]
The second bound uses the net approximation for large \(|H_-|\)
and the supremum bound for small \(|H_-|\).

For a fixed \(v_*\), the differences \(D_v=V_v-V_{v_*}\)
have zero mean and zero divergence. Write \(D_v=\Div\Psi_v\),
where \(\Div\) is row divergence, using the antisymmetric matrices
\[
 (\Psi_v)_{i\ell}
  =\partial_\ell\Delta^{-1}(D_v)_i
                -\partial_i\Delta^{-1}(D_v)_\ell .
\]
For integer \(\lambda>0\) put
\[
 U_\lambda(x)=V_{v_*}(\lambda x)+
  \lambda^{-1}\sum_v\Div_x\big(\chi_v(H_-(x))\Psi_v(\lambda x)\big).
\]
Since double divergence of an antisymmetric tensor is zero,
\(\dv U_\lambda=\lambda N_jg_j(\lambda\cdot)\).
The product rule shows that \(U_\lambda-G(x,\lambda x)\)
is a sum of terms
\(\lambda^{-1}\Psi_v(\lambda x)\nabla_x[\chi_v(H_-(x))]\).
At step \(j\) their numerators are bounded uniformly over all
previous coefficients in \([-1,1]\) and all allowable level
histories. There are finitely many histories and, with a history
fixed, the formulas for \(H_-\) and its derivatives depend
continuously on the earlier coefficients on a compact cube.
Choose \(\lambda_j\) so the error is at most \(2^{-j}\), and
increase it beyond all earlier frequency norms to separate spectra.
All \(g_j\) have zero mean.

With \(H_j=H_-+a_j U_{\lambda_j}\), the field being added has
\(\|U_{\lambda_j}\|_\infty\le C\eta^{-b}\) and
\(|H_-\cdot U_{\lambda_j}|\le C\eta(1+|H_-|)\).
For \(B=\max_{0\le j\le M}\|H_j\|_\infty\), expand the squares and
sum through the step attaining \(B\). This gives
\[
 B^2\le C\sum_{j=1}^M |a_j|^2\eta_j^{-2b}
       + C(1+B)\sum_{j=1}^M |a_j|\eta_j .
\]
The first sum is at most \(\sum|a_j|^p\) by \eqref{eq:exp}, and
the second is at most \(2\sum(2^{-j}|a_j|+|a_j|^p)\le4\).
Thus \(B\) is bounded independently of \(M\) and the coefficients.
Summing the divergences proves the assertion for \(H=H_M\).
\end{proof}

Define \(Q_j=\lambda_j N_j g_j(\lambda_j\cdot)\).
Lemma~\ref{lem:glue}, integration by parts, and \(\ell_p\)-\(\ell_q\)
duality give a bounded operator \(Af=(\int fQ_j)_j\) into
\(\ell_q\), with \(\|Af\|_q\le C\|\nabla f\|_1\).
Define \(S:\ell_2\to H_{1,n}\) on the unit vectors by
\[
 Se_j=\frac{g_j(\lambda_j\cdot)}
                {\lambda_j N_j\|g_j\|_2^2}.
\]
These functions have uniformly bounded \(H_{1,n}\) norms by
\eqref{eq:gj}, and are orthogonal there by disjointness of spectra.
Thus \(S\) is bounded and \(AJ_{1,n}Se_j=e_j\) by the normalization.
This proves the asserted positive factorizations in dimensions
three and four at order one. Ignoring extra coordinates and
averaging on the return give the higher-dimensional results.
Lemma~\ref{lem:order} raises the order in all of them.

\section{Isomorphic consequences}

The positive factorizations extend to the complex field by
complexification. For the negative compactness result, restrict
a complex operator to real inputs and regard its Hilbert target
as a real Hilbert space. The images of the real and imaginary
parts of a bounded set in \(H_{k,n}\) each have compact closure.
Thus the result also holds for complex inputs. A complex
factorization of \(\iota_{2,q}\) through \(X_{k,2}\) would give
a real factorization through two copies of the real \(X_{k,2}\),
by taking real and imaginary parts after the first map and the
real part of the final output. Lemma~\ref{lem:cubes} embeds those
two copies complementably into a single real \(X_{k,2}\).
The planar obstruction therefore holds over both fields.

In one variable \(f\mapsto f^{(k)}+\int f\) is an isomorphism
from \(X_{k,1}\) onto \(L^1(\T)\). For the inverse take mean-zero
periodic primitives \(k\) times of the mean-zero part and add
back the mean. The Dunford--Pettis property of \(L^1\) gives
Theorem~\ref{thm:main}(i)--(ii) in dimension one, since every
bounded map into a Hilbert space is weakly compact.

In dimensions \(n\le3\) a projection onto a complemented
Hilbert subspace is completely continuous by Theorem~\ref{thm:main}(ii),
so that subspace must be finite-dimensional. For \(n\ge4\) the
identity factorization supplies a bounded projection. An uncomplemented
copy exists in every dimension, using the \(k\)-fold primitives of
the Rademacher functions in one variable and Khintchine's inequality.
A projection onto this particular copy would restrict to a projection
on \(X_{k,1}\simeq L^1(\T)\), which is impossible by Dunford--Pettis.
Together with the Hilbert quotient argument of Section~\ref{sec:weak}, this
completes Theorem~\ref{thm:main}.

Factorization through a Banach space is stable under replacing
the space by an isomorphic one or by a larger space in which it
is complemented. If \(n>m\) with \(m=1\), use the classical
noncomplementation theorem of Pe{\l}czy\'nski and Wojciechowski
\cite[Corollary 1.2]{PWlattice} together with the Euclidean
identification in Proposition~\ref{prop:self}.
For \(m=2\) use the two results on \(\iota_{2,201/100}\).
For \(m=3\) use the complemented Hilbert subspace in dimensions
at least four. This proves the last assertion of
Theorem~\ref{thm:seqmain}.

\section*{Use of generative AI}

This manuscript was developed in an extended dialogue with
OpenAI's ChatGPT. The human researcher selected the problems,
provided mathematical context and references, and steered the
investigation toward the critical dimension, higher orders, and
complemented embeddings. AI was used to propose proof strategies,
develop substantive parts of the arguments, compare intermediate
claims with the literature, and revise the exposition and
\LaTeX{} source. In particular it developed the local martingale
argument, the signed-block divergence construction, and the
radial Hessian estimate. The human author is responsible for the
proofs, citations, and final version submitted for publication.


{\small
\begin{thebibliography}{99}

\bibitem{deLeeuw}
K. de Leeuw, \emph{On \(L_p\) multipliers},
Ann. of Math. (2) \textbf{81} (1965), 364--379.

\bibitem{Gerard}
P. G\'erard, \emph{Microlocal defect measures},
Comm. Partial Differential Equations \textbf{16} (1991), 1761--1794.
\href{https://doi.org/10.1080/03605309108820822}{DOI}.

\bibitem{GRS}
A. Guerra, B. Rai\c{t}\u{a} and M. R. I. Schrecker,
\emph{Compensated compactness: continuity in optimal weak topologies},
J. Funct. Anal. \textbf{283} (2022), no.~7, 109596.
\href{https://doi.org/10.1016/j.jfa.2022.109596}{DOI}.

\bibitem{IK}
A. Iosevich and M. N. Kolountzakis,
\emph{The discrepancy of a needle on a checkerboard, II},
Unif. Distrib. Theory \textbf{5} (2010), no.~2, 1--13.
\href{https://arxiv.org/abs/0811.3005}{arXiv:0811.3005}.

\bibitem{KPW}
K. Kazaniecki, P. Pakosz and M. Wojciechowski,
\emph{An invariant version of the little Grothendieck theorem for
Sobolev spaces}, Israel J. Math. \textbf{244} (2021), 33--47.
\href{https://doi.org/10.1007/s11856-021-2166-5}{DOI}.

\bibitem{KNW}
K. Kazaniecki, F. Nazarov and M. Wojciechowski,
\emph{Absence of the Dunford--Pettis property for
\(\dot W^{1,1}(\Omega)\) and \(\dot{BV}(\Omega)\) in dimensions \(>1\)},
joint work announced by F. Nazarov at the Ohio State University
Joint SiGMA and Analysis and Operator Theory Seminar,
24 September 2026.
\href{https://math.osu.edu/events/joint-sigma-and-analysis-and-operator-theory-seminar-fedor-nazarov-0}{Seminar abstract}.

\bibitem{PWpaley}
A. Pe{\l}czy\'nski and M. Wojciechowski,
\emph{Paley projections on anisotropic Sobolev spaces on tori},
Proc. Lond. Math. Soc. (3) \textbf{65} (1992), 405--422.
\href{https://doi.org/10.1112/plms/s3-65.2.405}{DOI}.

\bibitem{PWlattice}
A. Pe{\l}czy\'nski and M. Wojciechowski,
\emph{Sobolev spaces in several variables in \(L^1\)-type norms are
not isomorphic to Banach lattices}, Ark. Mat. \textbf{40} (2002),
363--382. \href{https://doi.org/10.1007/BF02384541}{DOI}.

\bibitem{Stein}
E. M. Stein, \emph{Singular integrals and differentiability properties
of functions}, Princeton Mathematical Series, vol.~30,
Princeton University Press, Princeton, NJ, 1970.

\bibitem{Tartar}
L. Tartar, \emph{H-measures, a new approach for studying homogenisation,
oscillations and concentration effects in partial differential equations},
Proc. Roy. Soc. Edinburgh Sect. A \textbf{115} (1990), 193--230.

\bibitem{Young}
N. Hungerb\"uhler, \emph{A refinement of Ball's theorem on Young measures},
New York J. Math. \textbf{3} (1997), 48--53.
\href{https://nyjm.albany.edu/j/1997/3-3.html}{Journal}.

\end{thebibliography}
}
\end{document}